\documentclass[12pt,notitlepage,a4paper,reqno,ps]{amsart}
\usepackage{eurosym}
\usepackage{amssymb}
\usepackage{amstext}
\usepackage[pdftex]{color, graphicx}
\usepackage{hyperref}
\usepackage{cleveref}
\usepackage{enumitem}
\usepackage{esint}
\usepackage{bbm}
\usepackage[style=numeric, maxbibnames=99]{biblatex}
\renewbibmacro*{in:}{}
\usepackage{graphicx} 

\newcommand{\N}{\mathbb{N}}
\newcommand{\R}{\mathbb{R}}

\newcommand{\e}{\varepsilon}

\newtheorem{thm}{Theorem}[section]
\newtheorem{prop}[thm]{Proposition}
\newtheorem{lemma}[thm]{Lemma}

\newtheorem{definition}[thm]{Definition}

\newcommand{\nc}{\normalcolor}
\newcommand{\blue}{\color{black}}

\usepackage{geometry}
\allowdisplaybreaks[4]

\title[Sharp Lipschitz regularity for obstacle problems]{Sharp Lipschitz regularity for obstacle problems }

\date{}

\author[R. Giova, A.G. Grimaldi, A. Torricelli]{Raffaella Giova, Antonio Giuseppe Grimaldi, Andrea Torricelli}
\address{Raffaella Giova\\ DiSEG, Università degli Studi di Napoli ``Parthenope'', Via Generale Parisi, 13, 80132 Napoli, Italy.}
\email{ raffaella.giova@uniparthenope.it }
\address{Antonio Giuseppe Grimaldi\\ Dipartimento di Ingegneria, Università degli Studi di Napoli ``Parthenope'',
Centro Direzionale Isola C4, 80143 Napoli, Italy.} \email{antoniogiuseppe.grimaldi@collaboratore.uniparthenope.it }
 \address{Andrea Torricelli\\
Dipartimento di Matematica, Università di Trento, Via Sommerive 14, 38123 Trento, Italy.}
\email{andrea.torricelli@unitn.it}

\begin{document}
\maketitle
\begin{abstract}
\vspace{1 cm}
 We establish the local Lipschitz continuity of solutions to a class of nonlinear obstacle problems under the sharp assumption  $\psi \in W^{1,\infty}$ locally without requiring the second order differentiability of the obstacle assumed in previous results.
Moreover, this is the first regularity result for obstacle problems involving integral functionals that are strictly convex only at infinity.
\end{abstract}
\section{Introduction}
Consider the integral functional
\begin{equation*}
\label{funz-modello}
\mathcal{F}(u)=\int_{\Omega} f(Du) \, dx.
\end{equation*}
Our aim is to prove the local Lipschitz continuity of solutions to the problem
\begin{equation}
\label{problema}
        \min_{u\in K_\psi(\Omega)}\mathcal{F}(u),
\end{equation}
 where $\Omega\subset\R^n$ is a bounded open set, $n\in\N$, with $n\ge 2$, the energy density $f:\R^n\to \R$ is a non-negative, convex function such that $f \in C(\R^n)\cap \blue C^2(\R^n\setminus B_{t_0}(0))\nc$, for some $t_0 >0$, and 
 \begin{equation*}
     K_\psi(\Omega):=\left\{u\in W^{1,p}_{\mathrm{loc}}(\Omega): u\ge \psi \text{ a.e.\ in }\Omega\right\},
 \end{equation*}
 where $\psi\in W^{1,p}_{\mathrm{loc}}(\Omega)$ is a given obstacle.
\\ The main novelty of our result is to prove the local Lipschitz
continuity of local minimizers of \eqref{problema} under the 
assumption
\begin{equation*}
    \psi\in W^{1,\infty}_{\mathrm{loc}}(\Omega),
\end{equation*}
no second order
differentiability of the obstacle is required. In particular, we assume that the obstacle is as regular as 
the solutions of \eqref{problema}. This assumption is sharp
for a Lipschitz regularity result, since the solutions may coincide
with the obstacle on a set of positive measure.\\
 
\noindent
On the lagrangian $f$ we assume the following hypotheses
 \begin{equation}\label{H3}
     \nu |\xi|^p \le f(\xi) \le L(1+|\xi|^p) \tag{H1}
 \end{equation}
for an exponent $p>1$, some positive constants $\nu$, $L$ and every $\xi \in \mathbb{R}^n$\nc. We assume that  $f$ satisfies the following conditions:
 \begin{equation}
\label{H1}
\begin{cases}
   c_1|\xi|^{p-2}|\lambda|^2\le \displaystyle\sum_{i,j=1}^n f_{\xi_i \xi_j}(\xi)\lambda_i\lambda_j\\
 |f_{\xi \xi}(\xi)|\le c_2 |\xi|^{p-2}
\end{cases}
\tag{H2}
\end{equation}
      for all $\xi,\lambda\in\R^n$, with $|\xi| \ge t_0 $, for some positive constants $c_1$, $c_2$. We notice that, without loss of generality, by rescaling $f( \xi)$ to $f( t_0 \xi)$ and $\psi$ to $\widetilde \psi = \psi/t_0$, we can assume $f$ satisfying assumption \eqref{H1} with $t_0 = 1$. 

\medskip

We note that our functional $\mathcal{F}$ falls into the category of \textit{asymptotically convex} functionals, i.e.\ integral functionals whose density is uniformly convex only at infinity. This
class of functionals was first studied by Chipot and Evans in \cite{chipot} and received a lot of attention since then (see also \cite{AGPdN,BoDuGiPa,CoFi1,CoFi2,CGPdN1,CGPdN2,EMM,fonsecafuscomarcellini,FPdNV2,GiaMo,Grimaldi24,GMPdN,GRJEPE,LPdNV,Pic,Ray,Russo25,ScheS}
for extensions to various other settings). 
\\As far as we know, obstacle problems associated to integral functionals satisfying strict convexity only at infinity have not been studied before. Here, we provide a first contribution in this direction.

\medskip
The study of obstacle problems started with the fundamental works by Stampacchia \cite{stampacchia} and Fichera \cite{fichera} and has since then attracted much attention.
It is usually observed that the regularity of the solutions to the obstacle problems is influenced by the one of the obstacle; for example, for linear obstacle problems, obstacle and solutions have the same regularity \cite{brezis.kinderlehrer,caffarelli.kinderlehrer,kinderlehrer.stampacchia}. This does not apply in the nonlinear setting, hence along the years there have been intense research activities in this direction.
\\ A first important result by Michael and Ziemer \cite{michael} establishes H\"older continuity of solutions to the
obstacle problem when the obstacle itself is H\"older continuous (see also \cite{eleuteri.h}). When the gradient of the obstacle is H\"older continuous, then the gradient of solutions is H\"older continuous  \cite{choe,choe.l,Lieberman1991}. Recently, these regularity results were extended to the Orlicz growth
setting by Karppinen and Lee
\cite{KarppinenLee2022}.

A classical strategy for establishing the Lipschitz regularity of
solutions to \eqref{problema} consists in showing that local
minimizers of \eqref{problema} solve a suitable nonlinear elliptic equation.  This linearization procedure has been developed in the classical theory of
variational inequalities and obstacle problems; see, among others,
\cite{Fuchs1985}. It was later applied by Fuchs and Mingione
\cite{FuchsMingione} in the study of constrained minimizers of variational
integrals with nearly linear growth. This method requires the existence and suitable
integrability of the second order derivatives of the obstacle $\psi$.

For non-autonomous functionals with standard $p$-growth, with $p\geq 2$,
the first local Lipschitz result in this direction was obtained by Benassi
and Caselli \cite{BenassiCaselli}. Assuming that the map 
$ x \mapsto f_\xi(x,\xi)$ is Lipschitz continuous and  $\psi\in W^{2,\infty}_{\mathrm{loc}}(\Omega)$,
the authors proved that local minimizers of \eqref{problema} are  weak solutions of an elliptic equation of the form
\begin{equation}
    \operatorname{div}f_\xi(x,Du)
    =
    \operatorname{div}f_\xi(x,D\psi)\,
    \chi_{\{u=\psi\}}. \label{eq lin}
\end{equation}
The assumption $\psi\in W^{2,\infty}_{\mathrm{loc}}(\Omega)$, together
with the Lipschitz continuity of $x\mapsto f_\xi(x,\xi)$, ensures that the
right-hand side of \eqref{eq lin} is locally bounded. 
\\Lipschitz regularity for obstacle problems with non standard
$(p,q)$-growth has been obtained in
\cite{BertazzoniRicco,CaselliEleuteriPassarelli,DeFilippisMingioneARMA,
GiovaGrimaldiTorricelli}.

Here we continue the study of local Lipschitz regularity for obstacle
problems with standard $p$-growth. We prove that local Lipschitz
continuity of the obstacle is sufficient to obtain local Lipschitz
continuity of local minimizers. Compared with the previous results, we do
not require the existence of second order weak derivatives of $\psi$. Our result is new even for obstacle problems associated with the $p$-Laplacian (see \cite{choe,choe.l,DeFilippisMingioneARMA,FuchsMingione,Lieberman1991}). Moreover, it provides the first regularity result for obstacle
problems involving integral functionals that are strictly convex only at infinity. In particular, our result applies to the model functionals
$$\mathcal{F}_1(u)=\int_{\Omega} |Du|^p \, dx, \qquad \mathcal{F}_2(u)=\int_{\Omega} \left(|Du|-1 \right)_+^p \, dx.$$

\vspace{0.3cm}

To overcome the lack of second order regularity of the obstacle, we do
not use the fact that local minimizers of \eqref{problema} are solutions of an
elliptic equation of the type \eqref{eq lin}. Instead, we introduce the
penalized functional
\begin{equation}
     \mathcal F_\varepsilon(v)
    :=
    \int_\Omega
    \left[
        f(Dv)
        +\frac{1}{\varepsilon}
         \beta(\psi-v)
    \right]dx,
    \qquad \varepsilon>0, \label{penal fun!}
\end{equation}
where $\beta$ is a smooth, convex approximation of the positive part function. Then we are able to derive uniform a priori $L^\infty$-bounds for the gradient of
the penalized minimizers $u^\varepsilon$. Moreover, the approximating solutions $u^\varepsilon$ converge to a solution $u$ of \eqref{problema}, which inherits the local $L^\infty$-bound for its gradient. 
 The
proof of the uniform a priori estimates is inspired by the one proposed in
\cite{EMM, eleuteri2022local,torricelli2026local} in the framework of asymptotically convex functionals. We choose
$$   K_0=1+\|D\psi\|_{L^\infty(\Omega')}, \qquad \Omega' \Subset \Omega,$$
and test the differentiated Euler-Lagrange equation of \eqref{penal fun!} with
$$\phi_k
    =
    \eta^2 u^\varepsilon_{x_k}
    \Phi\bigl((|Du^\varepsilon|-K_0)_+\bigr), \quad k =1, \dots, n,$$
    where \blue$\Phi$ is a Lipschitz continuous function \nc such that $\Phi(0)=0$. In order to differentiate the Euler-Lagrange equation of \eqref{penal fun!}, we do not need the existence of second order derivatives of the obstacle.
The choice of the test function $\phi_k$ localizes the estimate to the non-contact set $\{ u^\e> \psi \}$.
Indeed, on the contact set $\{ u^\e= \psi \}$ one has $\{ Du^\e = D \psi \}$. Therefore, 
by the very definition of $K_0$,  
the set $\{|Du^\varepsilon|>K_0\}$ does not intersect the contact set.

     \medskip
     
    We are now almost ready to state our main result, but before that we need to introduce the notion of {\it local minimizer}.
    
    \begin{definition}[Local minimizer]
\label{local_min}
 We say that $u\in K_\psi(\Omega)$ is a \textit{local minimizer} of \eqref{problema} if  
\begin{equation*}
\int_{\Omega ^{\prime }}f(Du)\,dx\leq \int_{\Omega ^{\prime }}f(Du+D\varphi
)\,dx
\end{equation*}
for every open set $\Omega ^{\prime }\Subset
\Omega $ and for every $\varphi \in W^{1,p}_0(\Omega')$ such that $u+\varphi \ge \psi$.
\end{definition}

    \begin{thm}
    \label{epsilon Lipschitz}
    Let $\psi \in W^{1,\infty}_{loc}(\Omega)$. Assume that $f$ satisfies assumptions \eqref{H3}, \eqref{H1}.
Let $u\in K_\psi(\Omega)$ be a local minimizer of \eqref{problema}.
Then, for every $0<\rho<R \le \rho+1$ such that $B_\rho \Subset B_R \Subset \Omega$, we have
\begin{equation}
     \Vert D {u} \Vert_{L^\infty(B_{\rho})}
\le \dfrac{C}{(R-\rho)^\sigma}  \left(
\int_{B_{R}} \left[
|Du|^p+\Vert D \psi \Vert_{L^\infty(B_R)}^p+1 \right] \, dx
\right)^{\frac{1}{p}} , \notag
    \end{equation}
    for some positive constants $C=C(n,p,\nu,L,c_1,c_2)$ and $\sigma=\sigma(n,p)$.
\end{thm}

The paper is organized as follows. In Section \ref{not} we introduce the penalized
problems and recall an approximation result for the integrand. In
Section \ref{a priori sec} we derive a uniform $L^\infty$-bound for gradient of
regular minimizers of the penalized functionals. Section \ref{pass to the limit} is devoted to the proof of Theorem \ref{epsilon Lipschitz}. 
 
 \section{Notation and Preliminary}\label{not}

First, we define for $\varepsilon>0$ the penalized functional
\begin{equation}
    \label{approx functional}
\mathcal{F}_\e(v):=
    \int_\Omega \left[ f(Dv) +\frac{1}{\e}\beta(\psi-v) \right]  dx, \quad v \in W^{1,p}_{loc}(\Omega),
\end{equation}
where $\beta\in C^\infty(\R)$ is a convex function satisfying
\begin{equation}
\label{A1}
\begin{cases}
    \beta(s)=0 &\quad \text{ if }s\le 0\\
 0< \beta(s) \le s   &\quad \text{ if }s > 0\\
\beta'(0)=0
\end{cases}
\tag{A1}
\end{equation}

\blue A function $\beta$ satisfying assumption \eqref{A1} can be constructed as follows. Let $\vartheta\in C^\infty(\mathbb R)$ be non-decreasing, with $0\le\vartheta\le 1$, $\vartheta=0$ on $(-\infty,0]$, and $\vartheta=1$ on $[1,+\infty)$. Then, define
$$
\beta(s):=\int_0^s \vartheta(t)\,dt, \quad s \in \mathbb{R}.
$$ \nc

 We introduce the definition of local minimizers for the functional $\mathcal{F}_\e$ defined in \eqref{approx functional}.
\begin{definition}[Local $\e$-minimizer]
\label{local epsilon min}
We say that $u^\e \in W_{loc}^{1,p}(\Omega )$ is a \textit{local $\e$-minimizer} of \eqref{approx functional} if 
\begin{equation*}
\int_{\Omega ^{\prime }} \left[f(Du^\e) +\frac{1}{\e}\beta(\psi- u^\e) \right]dx\leq \int_{\Omega ^{\prime }} \left[f(Du^\e+D\varphi
)+\frac{1}{\e}\beta(\psi- u^\e-\varphi) \right]dx
\end{equation*}%
for every open set $\Omega ^{\prime }\Subset
\Omega $ and for every $\varphi \in W_{0}^{1,p}(\Omega ^{\prime })$.
\end{definition}

We recall the following lemma, which can be found in \cite{EMM}.
\begin{lemma}\label{emm lemma}
Let $\sigma_0>0$. There exists a constant $c$, depending on
$\sigma_0$ but independent of $\sigma \ge \sigma_0$ and of $s\ge 0$, such that
\begin{equation}
(1+s)^\sigma
\le
c\,\sigma^2
\left(
1+\int_0^s (1+\tau)^{\sigma-2}\tau\,d\tau
\right).
\notag
\end{equation}
\end{lemma}

From the previous lemma, we can easily derive the following
\begin{lemma}\label{emm lemma K}
Let $\sigma_0>0$ and $\blue M_0>0 \nc$. There exists a positive constant
$c=c(\sigma_0)$, independent of $\sigma\ge \sigma_0$, $t\ge0$,
and $\blue M_0>0 \nc$, such that
\begin{equation}
(M_0+t)^\sigma
\le
c\,\sigma^2
\left[
M_0^\sigma+
\int_0^t (M_0+s)^{\sigma-2}s\,ds
\right]. \label{2.6}
\end{equation}
\end{lemma}

\begin{proof}
Let $$t \ge 0 \quad \text{and} \quad \tau=\frac{t}{M_0}.$$
Applying Lemma \ref{emm lemma} with $s=\tau$, we obtain
\[
(1+\tau)^\sigma
\le
c\,\sigma^2
\left[
1+
\int_0^\tau (1+r)^{\sigma-2}r\,dr
\right],
\]
where $c=c(\sigma_0)$ is independent of $\sigma\ge\sigma_0$
and $\tau\ge0$. Multiplying both sides by $M_0^\sigma$, we get
\begin{align*}
(M_0+t)^\sigma
&=
M_0^\sigma
\left(1+\frac{t}{M_0}\right)^\sigma\\
&\le
c\,\sigma^2
\left[
M_0^\sigma+
M_0^\sigma
\int_0^{t/M_0}(1+r)^{\sigma-2}r\,dr
\right].
\end{align*}
By the change of variables $s=M_0r$, we have
\begin{align*}
M_0^\sigma
\int_0^{t/M_0}(1+r)^{\sigma-2}r\,dr
&=
M_0^\sigma
\int_0^t
\left(1+\frac{s}{M_0}\right)^{\sigma-2}
\frac{s}{M_0}\,\frac{ds}{M_0}=
\int_0^t (M_0+s)^{\sigma-2}s\,ds.
\end{align*}
Therefore, for all $t \ge0$
$$(M_0+t)^\sigma\le\,c\,\sigma^2\left[
M_0^\sigma+\int_0^t (M_0+s)^{\sigma-2}s\,ds
\right],$$
which proves the claim.
\end{proof}

The approximation procedure is based on the following result, which allows us to approximate $f$ with a sequence of regular functions (see \cite{EMM} for the proof).

\begin{prop}\label{approx result}
Let $f$ be satisfying assumptions \eqref{H3}, \eqref{H1}.
Then there exists a sequence of functions $ f^{\ell k}:\mathbb{R}^n\to [0,+\infty)$, defined by
$$f^{\ell k}(\xi)=f^{\ell}(\xi)+\dfrac{1}{k}(1+|\xi|^2)^\frac{p}{2},$$
such that  $f^{\ell}:\mathbb{R}^n\to [0,+\infty)$ are $C^2$-functions and
$$
f^{\ell k}(\xi)\to f(\xi), \qquad \text{as } \ell\to + \infty \text{ and }   k\to + \infty,$$
 for every
$\xi\in\mathbb{R}^n$, uniformly on
$ K$, whenever $K\subset\mathbb{R}^n$ is compact.
Moreover:

\begin{itemize}
\item there exist positive constants $\widetilde \nu, \widetilde L$, independent of $\ell$
and $k$, such that
\begin{equation}
\widetilde \nu |\xi|^p \le f^{\ell k}(\xi)
\le \widetilde L\bigl(1+|\xi|^p\bigr)
\notag
\end{equation}
for every $\xi\in\mathbb{R}^n$;

\item there exists $\tilde c_1>0$ such that, for every
$|\xi|>2 $,
\begin{equation}
\tilde c_1 |\xi|^{p-2} |\lambda|^2
\le
\sum_{i,j=1}^{n}
f^{\ell k}_{\xi_i\xi_j}(\xi)\lambda_i\lambda_j,
\qquad \forall \,\lambda\in\mathbb{R}^n;\notag\
\end{equation}

\item there exists $c(k)>0$ such that, for every
$\xi\in\mathbb{R}^n$ and
$\lambda\in\mathbb{R}^n$,
\begin{equation}
c(k)\bigl(1+|\xi|^2\bigr)^{\frac{p-2}{2}}
|\lambda|^2
\le
\sum_{i,j=1}^{n}
f^{\ell k}_{\xi_i\xi_j}(\xi)\lambda_i\lambda_j;
\notag
\end{equation}

\item there exists $\tilde c_2>0$ such that, for every
$|\xi|>2 $,
\begin{equation}
|f^{\ell k}_{\xi\xi}(\xi)|
\le
\tilde c_2\, |\xi|^{p-2};
\notag
\end{equation}

\item there exists $C(k)>0$ such that, for every $\xi\in\mathbb{R}^n$,
\begin{equation}
|f^{\ell k}_{\xi\xi}(\xi)|
\le
C(k)\bigl(1+|\xi|^2\bigr)^{\frac{p-2}{2}};
\notag
\end{equation}


\end{itemize}
\end{prop}

\section{A priori estimate}\label{a priori sec}

We prove a local a priori estimate for the $L^\infty$-norm of $Du^\e$.
\begin{lemma}
\label{epsilon apriori_estimate}
    Fixed $\e>0$, let $u^\e \in W^{1,\infty}_{loc}(\Omega)$ be a local $\e$-minimizer of \eqref{approx functional}, and assume that $f$ satisfies hypothesis \eqref{H1}. We a priori assume that $u^\e \in W_{\mathrm{loc}}^{2,\min \{2,p\}}(\Omega)$ and $(1+|Du^\e|^2)^{\frac{p-2}{2}}
|D^2u^\e|^2 \in L^1_{\mathrm{loc}}(\Omega)$.
    Given $\Omega' \Subset \Omega$, for every $0<\rho<R \le \rho+1$ such that $B_\rho \Subset B_R \Subset \Omega'$, then we have
    \begin{equation}
       \Vert Du^\e \Vert_{L^\infty(B_{{\rho}})}
\le
\dfrac{ C}{(R-\rho)^\sigma} 
\left(
\int_{B_{{R}}}
\left[|Du^\e|+\Vert D \psi \Vert_{L^\infty(\Omega')} +1\right]^p \, dx
\right)^{\frac{1}{p}}, \notag
    \end{equation} 
    for some positive constant $C=C( n,p,c_1,c_2)$, independent of $\varepsilon$, and ${\sigma}={\sigma}(n,p)>0$.
\end{lemma}
\begin{proof}
    Since $u_\e$ is a local $\e$-minimizer of \eqref{approx functional}, then on every $\Omega'\Subset \Omega$ it satisfies the Euler-Lagrange equation 
    \begin{equation*}
        \int_\Omega \sum_{i=1}^n \left[ f_{\xi_i}(D u^\e)\phi_{x_i} - \frac{1}{\e} \beta '(\psi-u^\e) \phi \right]dx=0, \text{ for every }\phi \in W_0^{1,p}(\Omega'),
    \end{equation*}
    where $\phi_{x_i}$ denotes the $i$-th component of $\nabla \phi$. Since by assumption $u^\e\in W_{\mathrm{loc}}^{2,\min \{2,p\}}(\Omega)$, the second variation
    \begin{equation}
    \label{EL2}
        \int_\Omega  \left[\sum_{i,j=1}^n f_{\xi_i\xi_j}(Du^\e)u^\e_{x_jx_k}\phi_{x_i} -\frac{1}{\e} \beta '' (\psi -u^\e) (\psi_{x_k}-u^\e_{x_k}) \phi \right] dx=0
    \end{equation}
    holds for every $k\in\{1,\dots,n\}$ and every $\phi\in W_0^{1,p}(\Omega')$. Fix $k\in \{1,\dots,n\}$ and let $\eta\in C^1_0(\Omega')$ such that $\eta=1$ on $B_\rho$, ${\rm supp}(\eta)\subset B_R$, and $|D \eta|\le \frac{2}{R-\rho}$. Moreover, let $\Phi:[0,\infty)\to[0,+\infty)$ be a non-negative, increasing, locally Lipschitz function, with $\Phi$ and $\Phi'$ bounded on $[0,+\infty)$, such that $\Phi(0)=0$.
    Finally, let $$K_0:=1+\Vert D \psi \Vert_{L^\infty(\Omega')}$$ and
    $$\phi:=\eta^2 u^\e_{x_k} \Phi(|Du^\e|-K_0)_+,$$
    where $\Phi(\cdot)_+$ denotes the composition of $\Phi$ with $(\cdot)_+$.\\
    Since $u^\e\in W^{2,\min\{2,p\}}(\Omega') \cap W^{1,\infty}(\Omega')$, then  $\phi\in W_0^{1,p}(\Omega')$ and 
    \begin{align*}
    \phi_{x_i}=2\eta\eta_{x_i}u^\e_{x_k}\Phi(|D u^\e|-K_0)_+ &+ \eta^2u^\e_{x_ix_k}\Phi(|Du^\e|-K_0)_+ \\
    &+ \eta^2u^\e_{x_k}\Phi'(|Du^\e|-K_0)_+[(|Du^\e|-K_0)_+]_{x_i}.
    \end{align*}
Plugging $\phi$ in \eqref{EL2} we get
\begin{align}
0
&=
\int_{\Omega}
2\eta \Phi(|Du^\e|-K_0)_+
\sum_{i,j=1}^n
f_{\xi_i\xi_j}(Du^\e)\,
\eta_{x_i}u^\e_{x_k}u^\e_{x_jx_k}\,dx
\nonumber\\
&\quad+
\int_{\Omega}
\eta^2\Phi(|Du^\e|-K_0)_+
\sum_{i,j=1}^n
f_{\xi_i\xi_j}(Du^\e)\,
u^\e_{x_ix_k}u^\e_{x_jx_k}\,dx
\nonumber\\
&\quad+
\int_{\Omega}
\eta^2\Phi'(|Du^\e|-K_0)_+
\sum_{i,j=1}^n
f_{\xi_i\xi_j}(Du^\e)\,
u^\e_{x_k}u_{x_jx_k}
[(|Du^\e|-K_0)_+]_{x_i}\,dx
\nonumber\\
&\quad -\int_\Omega \frac{1}{\e}\eta^2 \beta '' (\psi -u^\e) (\psi_{x_k}-u^\e_{x_k})u^\e_{x_k} \Phi (|Du^\e|-K_0)_+ \, dx \notag\\
&=: I_{1k} + I_{2k} + I_{3k} - I_{4k} . \notag
\end{align}
Summing for $k\in\{1,\dots,n\}$ and \blue denoting by $I_j$ the resulting integrals\nc, we get
\begin{equation}\label{Eq1}
    I_2+I_3-I_{4}\le|I_1| .
\end{equation}
We estimate each term separately. We start from $I_4$. Since $\beta $ is a convex function and $\Phi$ is non-negative, we have
\begin{align*}
    I_4&=\int_\Omega \frac{1}{\e}\eta^2 \beta '' (\psi -u^\e)\Phi (|Du^\e|-K_0)_+\sum_{k=1}^n (\psi_{x_k}-u^\e_{x_k})u^\e_{x_k} \, dx\\
    &=\int_\Omega \frac{1}{\e}\eta^2 \beta '' (\psi -u^\e)\Phi (|Du^\e|-K_0)_+(D\psi\cdot Du^\e-|Du^\e|^2)dx\\
    &\le \int_\Omega \frac{1}{\e}\eta^2 \beta '' (\psi -u^\e)\Phi (|Du^\e|-K_0)_+(|Du^\e||D\psi|-|Du^\e|^2)dx\\
    &=\int_\Omega \frac{1}{\e}\eta^2 \beta '' (\psi -u^\e)\Phi (|Du^\e|-K_0)_+|Du^\e|(|D\psi|-|Du^\e|)dx\\
    &\le \int_\Omega \frac{1}{\e}\eta^2 \beta '' (\psi -u^\e)\Phi (|Du^\e|-K_0)_+|Du^\e|(K_0-|Du^\e|)dx,
\end{align*}
It follows that whenever $\Phi (|Du^\e|-K_0)_+>0$, it holds $K_0-|Du^\e|<0$ \blue and so
\begin{equation}
    I_4 \le 0. \label{i4}
\end{equation}\nc

We observe that
\begin{equation*}
    [(|Du^\e|-K_0)_+]_{x_i}=
    \begin{cases}
        \frac{1}{|Du^\e|}\sum_{k=1}^n u^\e_{x_ix_k} u^\e_{x_k} & \quad \text{if } |Du^\e|>K_0,\\
        0 &\quad \text{if }|Du^\e|\le K_0,
    \end{cases}
\end{equation*}
and by \eqref{H1} it holds
\begin{align}
    I_3 = & \int_{\Omega} \eta^2 \Phi'(|Du^\e|-K_0)_+ \sum_{i,j,k=1}^{n} f_{\xi _{i}\xi
_{j}}(Du^\e)u^\e_{x_{j}x_{k}}u^\e_{x_{k}}[(|Du^\e|-K_0)_+]_{x_{i}} \, dx\nonumber \\
= & \int_{\Omega} \eta^2 \Phi'(|Du^\e|-K_0)_+ |Du^\e|%
\sum_{i,j=1}^{n}f_{\xi _{i}\xi
_{j}}(Du^\e)[(|Du^\e|-K_0)_+]_{x_{j}}[(|Du^\e|-K_0)_+]_{x_{i}} \, dx \ge 0. \label{i3}
\end{align}
\blue Therefore, using \eqref{i4} and \eqref{i3} in \eqref{Eq1}\nc, we deduce
\begin{equation}\label{Eq delle I}
    I_2\le|I_1| .
\end{equation}
By assumption \eqref{H1}, we have
\begin{align}
    I_2 &=\int_{\Omega}
\eta^2\Phi(|Du^\e|-K_0)_+
\sum_{i,j,k=1}^n
f_{\xi_i\xi_j}(Du^\e)\,
u^\e_{x_ix_k}u^\e_{x_jx_k}\,dx \notag\\
&\ge c_1 \int_{\Omega}
\eta^2\Phi(|Du^\e|-K_0)_+
|Du^\e|^{p-2}\,
|D^2u^\e|^2\,dx. \label{I_2}
\end{align}

Now, we take care of $|I_1|$. We use, in order, Cauchy-Schwartz inequality, Young's inequality and \eqref{H1}.
\begin{align}
\label{I_1}
|I_{1}| & = \left | \int_{\Omega }2\eta \Phi (|Du^\e|-K_0)_+\sum_{i,j, k=1}^{n}f_{\xi
_{i}\xi _{j}}(Du^\e)u^\e_{x_{j}x_{k}}\eta _{x_{i}}u^\e_{x_{k}}\,dx\right| \nonumber\\
&\leq \int_{\Omega }2\Phi (|Du^\e|-K_0)_+\left( \eta
^{2}\sum_{i,j, k=1}^{n}f_{\xi _{i}\xi
_{j}}(Du^\e)u^\e_{x_{i}x_{k}}u^\e_{x_{j}x_{k}}\right) ^{\frac{1}{2}}\nonumber \\
& \qquad  \times \left(
\sum_{i,j, k=1}^{n}f_{\xi _{i}\xi _{j}}(Du^\e)\eta _{x_{i}}u^\e_{x_{k}}\eta
_{x_{j}}u^\e_{x_{k}}\right) ^{\frac{1}{2}}\,dx \nonumber\\
& \leq \frac{c_1}{2c_2}\int_{\Omega }\eta ^{2}\Phi
(|Du^\e|-K_0)_+\sum_{i,j, k=1}^{n}f_{\xi _{i}\xi
_{j}}(Du^\e)u^\e_{x_{i}x_{k}}u^\e_{x_{j}x_{k}}\,dx \nonumber \\%
& \qquad +C(c_1,c_2)\int_{\Omega }\Phi (|Du^\e|-K_0)_+\sum_{i,j, k=1}^{n}f_{\xi _{i}\xi
_{j}}(Du^\e)\eta _{x_{i}}u^\e_{x_{k}}\eta _{x_j}u^\e_{x_{k}}\,dx\nonumber\\
&\leq \frac{c_1}{2}\int_{\Omega }\eta ^{2}\Phi
(|Du^\e|-K_0)_+|Du^\e|^{p-2}|D^2u^\e|^2\,dx \nonumber\\
& \qquad +C(c_1,c_2)\int_\Omega |D\eta|^2\Phi
(|Du^\e|-K_0)_+ \sum_{k=1}^n (u^\e_{x_k})^2 |D u^\e|^{p-2} \, dx\nonumber\\
&\leq \frac{c_1}{2}\int_{\Omega }\eta ^{2}\Phi
(|Du^\e|-K_0)_+|Du^\e|^{p-2}|D^2u^\e|^2\,dx \nonumber\\
& \qquad +C(c_1,c_2)\int_\Omega |D\eta|^{2}\Phi
(|Du^\e|-K_0)_+ |D u^\e|^pdx .
\end{align}

Plugging \eqref{I_2}, \eqref{I_1} in \eqref{Eq delle I}, we get
\begin{align}
  &c_1 \int_{\Omega}
\eta^2\Phi(|Du^\e|-K_0)_+
|Du^\e|^{p-2}\,
|D^2u^\e|^2\,dx \notag\\ 
&\leq  \frac{c_1}{2}\int_{\Omega }\eta ^{2}\Phi
(|Du^\e|-K_0)_+|Du^\e|^{p-2}|D^2u^\e|^2\,dx \nonumber\\
& \qquad + C\int_{\Omega}
|D\eta|^2\,
\Phi(|Du^\e|-K_0)_+
|Du^\e|^p\,dx. \notag
\end{align}
Reabsorbing the first integral in the right-hand side by the left-hand side, we infer
\begin{align}
  &\int_{\Omega}
\eta^2\Phi(|Du^\e|-K_0)_+
|Du^\e|^{p-2}\,
|D^2u^\e|^2\,dx \leq C\int_{\Omega}
|D\eta|^2\,
\Phi(|Du^\e|-K_0)_+
|Du^\e|^p\,dx , \label{stima Phi}
\end{align}
for a positive constant $C$ depending on $n$, $c_1$, $c_2$, and independent of $\varepsilon$.

Let $\Phi(t)=(K_0+t)^{\gamma-2}t^2$, with $ \gamma\ge 0$. 
\blue We now approximate this function \(\Phi\) by a sequence of functions
\(\Phi_h\), each of them being equal to \(\Phi\) in the interval
\([0,h]\), and then extended to \([h,+\infty)\) with the constant value
\(\Phi(h)\). Since \(\Phi_h\) 
converges monotonically to
\(\Phi\), 
by inserting \(\Phi_h\) into \eqref{stima Phi}, it is
possible to pass to the limit as \(h\to+\infty\) by the Monotone
Convergence Theorem.  \nc

Hence, we obtain
\begin{align}
&\int_\Omega \eta^2
\bigl(K_0+(|Du^\e|-K_0)_+\bigr)^{\gamma+p-4}
(|Du^\e|-K_0)_+^{\,2}
|D^2u^\e|^2\,dx \notag \\
&\leq C\int_{\Omega}
|D\eta|^2\,
\bigl(K_0+(|Du^\e|-K_0)_+\bigr)^{\gamma+p}\,dx . \label{formula}
\end{align}

Now we denote for $t \ge 0$ and $\gamma \ge0$
\begin{equation*}
G(t)=K_0^\frac{\gamma+p}{2}+\int_0^t(K_0+s)^{\frac{\gamma+p}{2}-2}s\,ds.
\end{equation*}
We obtain
\begin{equation}
G(t)^{2} \leq 4(K_0+t)^{\gamma+p} \notag
\end{equation}
and
$$
G'(t)=(K_0+t)^{\frac{\gamma+p}{2}-2}\,t ,
$$
which give
\begin{align}
    \label{stimaDG^2}
    &|D [\eta \, G(|Du^\e|-K_0)_+]|^{2} \nonumber\\
&\leq  \,2\,|D\eta |^{2}[G(|Du^\e|-K_0)_+]^{2}+2\eta ^{2}[G^{\prime
}(|Du^\e|-K_0)_+]^{2}\,|D(|Du^\e|-K_0)_+|^{2}\nonumber \\
&\leq \,8 \,|D\eta |^{2} (K_0 + (|Du^\e|-K_0)_+)^{\gamma+p} \notag\\
& \qquad + \,8\,\eta
^{2}\,(K_0 + (|Du^\e|-K_0)_+)^{\gamma+p-4}\,(|Du^\e|-K_0)_+^{2}\,|D(|Du^\e|-K_0)_+|^{2} \notag\\
&\leq \,8 \,|D\eta |^{2} (K_0 + (|Du^\e|-K_0)_+)^{\gamma+p} \notag\\
& \qquad + \,8\,\eta
^{2}\,(K_0 + (|Du^\e|-K_0)_+)^{\gamma+p-4}\,(|Du^\e|-K_0)_+^{2}\,|D^2u^\e|^{2},
\end{align}
where in the last inequality we used Kato's inequality.
\\By \eqref{formula} and \eqref{stimaDG^2} we get
\begin{align}
    \label{piu}
    &\int_\Omega \left|D [\eta \, G(|Du^\e|-K_0)_+] \right|^{2} dx \le
C
\int_\Omega
\left(\eta^2+|D\eta|^2\right)
\bigl(K_0+(|Du^\e|-K_0)_+\bigr)^{\gamma+p}
\,dx.
\end{align}
Furthermore, by Sobolev inequality we have 
\begin{align}
    \label{meno}
    \left[\int_\Omega|\eta \, G(|Du^\e|-K_0)_+|^{2^*}dx\right]^{\frac{2}{2^*}}\le C_S \int_\Omega|D(\eta \, G(|Du^\e|-K_0)_+)|^{2}dx,
\end{align}
where as usual we set
$$2^*= 
\begin{cases}
    \frac{2n}{n-2} & \qquad \text{if } n \ge 3,\\
    \text{any finite exponent in } \left(2,+\infty \right) & \qquad \text{if } n=2.
\end{cases}$$
Combining \eqref{piu} and \eqref{meno}, we derive
\begin{align}
    \label{piu e meno}
    &\left[\int_\Omega|\eta \, G(|Du^\e|-K_0)_+|^{2^*}dx\right]^{\frac{2}{2^*}} \notag\\
    &\le
C
\int_\Omega
\left(\eta^2+|D\eta|^2\right)
\bigl(K_0+(|Du^\e|-K_0)_+\bigr)^{\gamma+p}
\,dx.
\end{align}
We use formula \eqref{2.6} in Lemma \ref{emm lemma K} with
$ \sigma=\frac{\gamma+p}{2}$ and $M_0=K_0$.
Since $\gamma\ge 0$, we have
$$\sigma\ge \sigma_0:=\frac{p}{2}>0,$$
and therefore
$$(K_0+t)^{\frac{\gamma+p}{2}}
\le
c\left(\frac{\gamma+p}{2}\right)^2
\left(
K_0^\frac{\gamma+p}{2}+\int_0^t (K_0+s)^{\frac{\gamma+p}{2}-2}s\,ds
\right)= c\left(\frac{\gamma+p}{2}\right)^2 G(t).$$
Therefore, if
$t = (|Du^\e|-K_0)_+$,
then for all $\gamma\ge 0$
$$\bigl(K_0+(|Du^\e|-K_0)_+\bigr)^{\frac{\gamma+p}{2}\,2^*}
\le
c^{2^*}
\left(\frac{\gamma+p}{2}\right)^{2\cdot 2^*}
\bigl[G(|Du^\e|-K_0)_+\bigr]^{2^*}$$
and by \eqref{piu e meno} we finally get for every $\gamma \ge 0$
\begin{align}
    \notag
    &\left[\int_\Omega\eta^{2^*}  \bigl(K_0+(|Du^\e|-K_0)_+\bigr)^{\frac{\gamma+p}{2}\,2^*}dx\right]^{\frac{2}{2^*}} \le C (\gamma+p)^4
\int_\Omega
\left(\eta^2+|D\eta|^2\right)
\bigl(K_0+(|Du^\e|-K_0)_+\bigr)^{\gamma+p}
\,dx, \notag
\end{align}
for a positive constant $C$ independent of $\gamma$ and $\varepsilon$.
Now, using the properties of $\eta$, we infer
\begin{align}
    \label{piu e meno2}
    &\left[\int_{B_\rho} \bigl(K_0+(|Du^\e|-K_0)_+\bigr)^{\frac{\gamma+p}{2}\,2^*}dx\right]^{\frac{2}{2^*}} \notag\\
    &\le \frac{C}{(R-\rho)^2} (\gamma+p)^4
\int_{B_R}
\bigl(K_0+(|Du^\e|-K_0)_+\bigr)^{\gamma+p}
\,dx,
\end{align}

Fix $\overline{\rho}<\overline{ R} \le \overline{\rho}+1$ such that  $B_{\overline \rho} \Subset B_{\overline R} \Subset \Omega'$ and let $\rho_i:= \overline{\rho} +\frac{ \overline{R} - \overline{ \rho}}{2^i}$ for $i \ge 1$ so that $\rho_i< \overline{R}$ and $\lim_{i\to \infty}\rho_i=\overline{\rho}$.
We define the sequence $\alpha_i$ by
\begin{equation}
\alpha_1:=0,
\qquad
\alpha_{i+1}:=\dfrac{2^*}{2}\left(p+\alpha_i \right)-p. \notag
\end{equation}
By induction it is not difficult to prove that for every $i \ge 1$
\begin{equation}
\alpha_i
=
 p \left( \frac{2^*}{2} \right)^{i-1}-p. \label{exp}
\end{equation}
We apply \eqref{piu e meno2} with
$$R=\rho_i,
\qquad
\rho=\rho_{i+1},
\qquad
\gamma=\alpha_{i},$$
and observe that
$$\rho_i-\rho_{i+1}=\frac{\overline{R}-\overline{\rho}}{2^{i+1}}, \qquad \dfrac{2}{2^*}=\dfrac{p+\alpha_i}{p+\alpha_{i+1}},$$
thus getting for every $i \ge 1$
\begin{align}
    \label{piu e meno3}
    &\left[\int_{B_{\rho_{i+1}}} \bigl(K_0+(|Du^\e|-K_0)_+\bigr)^{p+\alpha_{i+1}} dx\right]^{\frac{p+\alpha_i}{p+\alpha_{i+1}}} \le C_i \int_{B_{\rho_i}} (K_0 + (|Du^\e|-K_0)_+)^{p+\alpha_{i}}  dx,
\end{align}
where 
\begin{equation*}
     C_i:=  C_0 \,{2^{2(i+1)}} \left(\alpha_i+p \right)^4 
\end{equation*}
and 
\begin{equation*}
    C_0:= \dfrac{C}{(\overline{R}-\overline{\rho})^2} .
\end{equation*}
For every $i\ge 1$, we set
$$A_i:=
\left(
\int_{B_{\rho_i}}
\left(K_0+(|Du^\e|-K_0)_+\right)^{p+\alpha_i}\,dx
\right)^{\frac{1}{p+\alpha_i}}.$$
From \eqref{piu e meno3} and \eqref{exp}, we obtain 
\begin{equation}
A_{i+1} \le C_i^\frac{1}{p+\alpha_i}
A_i.
\label{iter}
\end{equation}
Iterating \eqref{iter} $i-1$ times, we obtain
\begin{equation}
    A_{i+1}\le A_1
\prod_{k=1}^{i}
 C_k^\frac{1}{p+\alpha_k}. \label{iter2}
\end{equation}
We claim that 
$$ \tilde{C}:=\prod_{k=1}^{\infty}
 C_k^\frac{1}{p+\alpha_k}= \prod_{k=1}^\infty C_0^\frac{1}{p+\alpha_k} \left({2^{2(k+1)}} \left(\alpha_k+p \right)^4 \right)^\frac{1}{p+\alpha_k}$$
is finite. First, we notice that 
\begin{align}
    \tilde{C}= C_0^{\sum_{k=1}^\infty \frac{1}{p+\alpha_k}} \exp \left(   \sum_{k=1}^\infty  \dfrac{\log \left( {2^{2(k+1)}} \left(\alpha_k+p \right)^4 \right)}{p+\alpha_k}\right). \notag
\end{align}
Now, we show that the two series appearing in the definition of $\tilde{C}$ are convergent. We have
\begin{align}
\sum_{k=1}^{\infty}
\frac{1}{p+\alpha_k}
= \dfrac{1}{p}\sum_{k=1}^{\infty}
\left(\frac{2}{2^*}\right)^{k-1} = \dfrac{1}{p} \dfrac{1}{1- \frac{2}{2^*}} =: \tilde{\sigma}. \label{cost sigma}
\end{align}

Exploiting the above computation and \eqref{exp}, we have
\begin{align*}
     &\sum_{k=1}^\infty  \dfrac{\log \left( {2^{2(k+1)}} \left(\alpha_k+p \right)^4 \right)}{p+\alpha_k} \notag\\
     &=  \log 4 \sum_{k=1}^\infty  \dfrac{k+1}{p+\alpha_k} +  4\sum_{k=1}^\infty  \dfrac{\log \left(  \alpha_k+p  \right)}{p+\alpha_k} \notag\\
     & \le \dfrac{\log 4 }{p} \sum_{k=1}^\infty (k+1) \left(\frac{2}{2^*}\right)^{k-1} +\,   \dfrac{4}{p} \sum_{k=1}^\infty  \log \left[ p \left( \dfrac{2^*}{2} \right)^{k-1}  \right]\left(\frac{2}{2^*}\right)^{k-1}  < + \infty.
\end{align*}
This proves the claim.

Finally, recalling the difinition of $K_0$ and letting $i\to+\infty$
in \eqref{iter2} yield
$$\Vert Du^\e \Vert_{L^\infty(B_{\overline{\rho}})}
\le
 \dfrac{\widetilde C}{(\overline{R}-\overline{\rho})^{2\tilde \sigma}} 
\left(
\int_{B_{\overline{R}}}
\left[|Du^\e|+\Vert D \psi \Vert_{L^\infty(\Omega')}+1 \right]^p\, dx
\right)^{\frac{1}{p}},$$
with $\tilde{C}$ positive constant independent of $\varepsilon$ and $\tilde{\sigma}$ defined at \eqref{cost sigma}. This completes the proof.
\end{proof}

\section{Proof of Theorem \ref{epsilon Lipschitz}}\label{pass to the limit}

Now, we are in position to give the proof of our main result.

\noindent
\begin{proof}[Proof of Theorem \ref{epsilon Lipschitz}.] 
Fix a ball
$B_R  \Subset \Omega$ and consider the problem
\begin{equation}
    \min \left\{  \int_{B_R} \left[f(Dv)+\dfrac{1}{\varepsilon} \beta(\psi-v)\right]  dx \, : \, v  \in u+W^{1,p}_0(B_R) \right\}.\label{approx e}
\end{equation}
\blue Since $f$ is $p$-coercive and convex, and $\beta$ is convex and non-negative, by the direct method of the Calculus of Variations there exists a solution $u^\e \in u+ W^{1,p}_0(B_R)$ to the problem \eqref{approx e}\nc.\\
Then, let $v^\e_{\ell k} \in u^\e+W^{1,p}_0(B_R)$ be the solution to the problem
\begin{equation}
    \min \left\{  \int_{B_R} \left[f^{\ell k}(Dv)+\dfrac{1}{\varepsilon} \beta(\psi-v) \right]  dx \, : \, v  \in u^\e+W^{1,p}_0(B_R) \right\}, \notag
\end{equation}
where functions $f^{\ell k}$ were defined in Proposition \ref{approx result}.
\\ Using the minimality of $v^\e_{\ell k}$ and Proposition \ref{approx result},  we get
\begin{align}
    \int_{B_R}|Dv^\e_{\ell k}|^p dx   &\le \int_{B_R}\left[ f^{\ell k}(D v^\e_{\ell k})+\dfrac{1}{\varepsilon} \beta(\psi-v^\e_{\ell k})  \right]dx  \notag\\
    &\le  \int_{B_R}\left[ f^{\ell k}(Du^\e)+\dfrac{1}{\varepsilon} \beta(\psi-u^\e) \right]dx \notag\\
    &\le \widetilde C \int_{B_R}\left[ f(Du^\e) + \dfrac{1}{\varepsilon} \beta(\psi-u^\e) +1\right]dx, \label{norma p!}
\end{align}
with $ \widetilde C$ positive constant independent of $\ell$, $k$ and $\varepsilon$. \\Moreover, by standard elliptic regularity \cite[Chapter 8]{giusti2003direct}, the minimizers $v^\e_{\ell k} \in W^{1,\infty}_{\mathrm{loc}}(B_R) \cap W^{2,\min \{ 2,p \}}_{\mathrm{loc}}(B_R) $ and $(1+|Dv^\e_{\ell k}|^2)^{\frac{p-2}{2}}
|D^2v^\e_{\ell k}|^2 \in L^1_{\mathrm{loc}}(B_R)$. Hence by Lemma \eqref{epsilon apriori_estimate}, for every $\rho < \tau < R$, with $\rho < \tau \le \rho+1$, the $v^\e_{\ell k}$'s satisfy 
\begin{align}
       &\Vert Dv^\e_{\ell k} \Vert_{L^\infty(B_{\rho})}\notag\\
&\le
\dfrac{\widetilde C}{(\tau-\rho)^\sigma} 
\left(
\int_{B_{{\tau}}}
\left[|Dv^\e_{\ell k}|+\Vert D \psi \Vert_{L^\infty(B_R)}+1 \right]^p \, dx
\right)^{\frac{1}{p}} \notag\\
&\le
\dfrac{\widetilde C}{(\tau-\rho)^\sigma} 
\left(
\int_{B_{{\tau}}}
\left[f(Du^\e)+ \dfrac{1}{\varepsilon} \beta(\psi-u^\e) +\Vert D \psi \Vert_{L^\infty(B_R)}^p+1 \right] \, dx
\right)^{\frac{1}{p}}, \label{a priori j}
    \end{align}
for a positive constant $\widetilde C$ independent of $\ell$, $k$ and $\varepsilon$, where we used \eqref{norma p!}.
\\Therefore, by \eqref{norma p!} and \eqref{a priori j}, there exists $\overline{u}^\e_k \in u^\e+W_0^{1,p}(B_R) $ such that, up to subsequences,
\begin{equation}
    v^\e_{\ell k} \rightharpoonup \overline{u}^\e_k \quad \text{weakly in } u^\e + W^{1,p}_0(B_R) \quad \text{as } \ell \to \infty, \label{weak p1}
\end{equation}
\begin{equation}
    v^\e_{\ell k} \rightharpoonup \overline{u}^\e_k \quad \text{weakly* in } W^{1,\infty}_{\mathrm{loc}}(B_R) \quad \text{as } \ell \to \infty. \notag
\end{equation}
Letting $\ell \to \infty$ in \eqref{norma p!} and \eqref{a priori j}, we get
\begin{align}
    \int_{B_R}|D\overline{u}^\e_{ k}|^p dx   
    &\le {\widetilde C} \int_{B_R}\left[ f(Du^\e) + \dfrac{1}{\varepsilon} \beta(\psi-u^\e) +1\right]dx, \notag
\end{align}
and
\begin{align}
       \Vert D\overline{u}^\e_{ k} \Vert_{L^\infty(B_{\rho})}
&\le
\dfrac{\widetilde C}{(\tau-\rho)^\sigma}  
\left(
\int_{B_{{\tau}}}
\left[f(Du^\e)+ \dfrac{1}{\varepsilon} \beta(\psi-u^\e) +\Vert D \psi \Vert_{L^\infty(B_R)}^p+1 \right] \, dx
\right)^{\frac{1}{p}}. \label{linfty k}
    \end{align}
    Hence, there exists $\overline{u}^\e \in u^\e+W_0^{1,p}(B_R) $ such that, up to subsequences,
\begin{equation}
    \overline{u}^\e_{ k} \rightharpoonup \overline{u}^\e \quad \text{weakly in } u^\e + W^{1,p}_0(B_R) \quad \text{as } k \to \infty, \label{weak p}
\end{equation}
\begin{equation}
    \overline{u}^\e_{ k} \rightharpoonup \overline{u}^\e \quad \text{weakly* in } W^{1,\infty}_{\mathrm{loc}}(B_R) \quad \text{as } k \to \infty. \label{weak*}
\end{equation}
 Now, we show that $\overline{u}^\e$ is a solution to \eqref{approx e}. By \eqref{weak p1}, the weak lower semicontinuity of the functional $v \mapsto \int_{B_\rho} f(Dv)\,dx$, the convexity of $\beta$, the minimality of $v^\e_{\ell k}$, we find that
\begin{align}
   &\int_{B_\rho} \left[ f(D \overline{u}^\e_k)+ \dfrac{1}{\varepsilon} \beta(\psi-\overline{u}^\e_k)  \right]dx \notag\\
   &\le \liminf_{\ell \to \infty} \int_{B_\rho} \left[ f(D v^\e_{ \ell k})+ \dfrac{1}{\varepsilon} \beta(\psi-v^\e_{ \ell k}) \right]dx \notag\\ 
   &=   \liminf_{\ell \to \infty} \int_{B_\rho} \left[ f^{\ell }(D v^\e_{\ell k})+ \dfrac{1}{\varepsilon} \beta(\psi-v^\e_{ \ell k})  \right]dx \notag\\ 
   &\le \liminf_{\ell \to \infty} \int_{B_\rho}\left[ f^{\ell }(D v^\e_{\ell k})+  \dfrac{1}{k}(1+|Dv^\e_{\ell k}|^2)^\frac{p}{2}+ \dfrac{1}{\varepsilon} \beta(\psi-v^\e_{\ell k})   \right]dx \notag\\
   &\le \liminf_{\ell \to \infty} \int_{B_R}\left[ f^{\ell }(D u^\e)+  \dfrac{1}{k}(1+|Du^\e|^2)^\frac{p}{2}+ \dfrac{1}{\varepsilon} \beta(\psi-u^\e)  \right]dx \notag\\
   & =\int_{B_R}\left[ f(D u^\e)+  \dfrac{1}{k}(1+|Du^\e|^2)^\frac{p}{2}+ \dfrac{1}{\varepsilon} \beta(\psi-u^\e)  \right]dx , \notag
\end{align}
where in the third line we used \eqref{a priori j} and that $f^{\ell } \to f$ uniformly on compact sets by Proposition \ref{approx result} and in the last line we used Dominated Convergence Theorem.
\\Then, letting $\rho \to R$, we get
\begin{align*}
    &\int_{B_R} \left[ f(D \overline{u}^\e_k)+ \dfrac{1}{\varepsilon} \beta(\psi-\overline{u}^\e_k)  \right]dx \\
    & \le \int_{B_R}\left[ f(D u^\e)+  \dfrac{1}{k}(1+|Du^\e|^2)^\frac{p}{2}+ \dfrac{1}{\varepsilon} \beta(\psi-u^\e)   \right]dx , \notag
\end{align*}
By \eqref{weak p}, we have
\begin{align}
   &\int_{B_R} \left[ f(D \overline{u}^\e)+ \dfrac{1}{\varepsilon} \beta(\psi-\overline{u}^\e)  \right]dx \notag\\
   &\le \liminf_{k \to \infty} \int_{B_R} \left[ f(D \overline{u}^\e_k)+ \dfrac{1}{\varepsilon} \beta(\psi-\overline{u}^\e_k)  \right]dx \notag\\
   & \le \liminf_{k \to \infty}\int_{B_R}\left[ f(D u^\e)+  \dfrac{1}{k}(1+|Du^\e|^2)^\frac{p}{2}+ \dfrac{1}{\varepsilon} \beta(\psi-u^\e)   \right]dx \notag\\
   &= \int_{B_R}\left[ f(D u^\e)+   \dfrac{1}{\varepsilon} \beta(\psi-u^\e)  \right]dx. \notag 
\end{align}
Therefore, we can conclude that $\overline{u}^\e$ is a minimizer of \eqref{approx e}.

\blue Letting $k\to \infty$ in \eqref{linfty k}\nc, by \eqref{weak*} we get 
\begin{align}
       &\Vert D \overline {u}^\e \Vert_{L^\infty(B_{\rho})} \notag\\
& \le
\dfrac{\widetilde C}{(\tau-\rho)^\sigma} 
\left(
\int_{B_{{\tau}}}
\left[f(D  u^\e)+\dfrac{1}{\varepsilon} \beta(\psi-  u^\e) +\Vert D \psi \Vert_{L^\infty(B_R)}^p+1 \right] \, dx
\right)^{\frac{1}{p}}. \label{a priori epsilon}
    \end{align} 
Now, by the minimality of $ u^\e$, the fact that $u \ge \psi$ and \eqref{H3}, we have
\begin{align}
    \int_{B_R} \left[f(D  u^\e)+\dfrac{1}{\varepsilon} \beta(\psi- u^\e)\right]dx \le & \int_{B_R} f(Du)\,dx \le L\int_{B_R}(1+|Du|^p) dx. \label{stima1.}
\end{align}
Inserting estimates \eqref{stima1.} in \eqref{a priori epsilon} and choosing $\tau=\frac{R+\rho}{2}$, we find that
\begin{equation}
       \Vert D \overline {u}^\e \Vert_{L^\infty(B_{\rho})}
\le\dfrac{\widetilde C}{(R-\rho)^\sigma}\left(
\int_{B_{R}}
\left[ |Du|^p+\Vert D \psi \Vert_{L^\infty(B_R)}^p+1
\right] \, dx \right)^{\frac{1}{p}}, \label{a priori epsilon1}
    \end{equation}
    with $\tilde{C}$ positive constant independent of $\varepsilon$. 

Then using \eqref{H3}, the fact that $\beta \ge 0$, the minimality of $\overline u^\e$ and the fact that $u \ge \psi$, we get
\begin{align}
    \int_{B_R}|D \overline u^\e|^p \,dx &\le C \int_{B_R}\left[ f(D \overline u^\e)+\dfrac{1}{\varepsilon} \beta(\psi-\overline u^\e) +1\right]dx \notag\\
    &\le C \int_{B_R}\left( f(Du)+1\right)dx, \notag
\end{align}
with $C$ positive constant independent of $\varepsilon$. Therefore, there exists $\overline{u} \in u+W^{1,p}_0(B_R) $ such that, up to subsequences,
\begin{equation}
    \overline u^\e \rightharpoonup \overline{u} \quad \text{weakly in } u+W^{1,p}_0(B_R) .\label{weak conv}
\end{equation}
Now, we want to show that $\overline{u}$ is a solution to \eqref{problema}. We start by proving that $\overline{u} \ge \psi$ a.e.\ in $B_R$. Using the minimality of $\overline u^\e$ and the fact that $u \ge \psi$, we have
\begin{align}
\dfrac{1}{\varepsilon}\int_{B_R} \beta(\psi-\overline u^\e)\, dx  \le  \int_{B_R}\left[ f(D \overline u^\e)+\dfrac{1}{\varepsilon} \beta(\psi-\overline u^\e) \right]dx \le  \int_{B_R}f(Du)\,dx.\notag
\end{align}
\blue Then, using \eqref{weak conv} and the fact that $\beta$ is convex and non-negative, we get
\begin{equation}
   0 \le  \int_{B_R} \beta(\psi-\overline{u}) \,dx\le \liminf_{\varepsilon \to 0} \int_{B_R} \beta(\psi-\overline{u}_\varepsilon) \,dx \le \lim_{\varepsilon \to 0}\varepsilon \int_{B_R}f(Du)\,dx= 0. \label{lim0}
\end{equation}\nc
Hence, by \eqref{lim0} and assumption \eqref{A1}, we infer that $\overline{u} \ge \psi$ a.e.\ in $B_R$.
\\Since the functional $v \mapsto \int_{B_R} f(Dv)\,dx$ is weakly lower semicontinuous, $\beta \ge 0$ and \eqref{weak conv} holds, we find that
\begin{align}
   \int_{B_R} f(D \overline{u})\,dx & \le \liminf_{\e \to 0} \int_{B_R} f(D\overline u^\e) \,dx \notag\\ 
   &\le \liminf_{\e \to 0} \int_{B_R}\left[ f(D \overline u^\e)+\dfrac{1}{\varepsilon} \beta(\psi-\overline u^\e) \right]dx \notag\\
   &\le \int_{B_R} f(D u)\,dx, \notag
\end{align}
where in the last inequality we used the minimality of $\overline u^\e$ and the fact that $u \ge \psi$. This proves the claim.

    Eventually, by \eqref{weak conv}, letting $\varepsilon \to 0$ in \eqref{a priori epsilon1} gives that
\begin{equation}
       \Vert D \overline{u} \Vert_{L^\infty(B_{\rho})}
\le\dfrac{\widetilde C}{(R-\rho)^\sigma}\left(
\int_{B_{R}} \left[
|Du|^p+\Vert D \psi \Vert_{L^\infty(B_R)}^p+1 \right] \, dx
\right)^{\frac{1}{p}}. \label{stima infty!!!}
    \end{equation}
Since $f=f(\xi)$ is not strictly convex for every $|\xi|>0$, we may not conclude that $ \overline{u}=u$ a.e.\ in $B_R$. In order to show that $u$ is locally Lipschitz continuous, we argue as in \cite{eleuteri2016lipschitz,fonsecafuscomarcellini}. Set
$$ \Sigma = \left\{  x \in B_R : \left|  \dfrac{D \overline{u}(x)+D u(x)}{2} \right| >1 \right\} \quad \text{and} \quad w=\dfrac{\overline{u}+u}{2}.$$
If $\Sigma$ has positive measure, then from the convexity of $f$, we have
\begin{equation}\label{eq1}
    \int_{B_R \setminus \Sigma} f(Dw)\,dx \le \dfrac{1}{2} \int_{B_R \setminus \Sigma} f(D \overline{u})\,dx + \dfrac{1}{2} \int_{B_R \setminus \Sigma} f(D u)\,dx.
\end{equation}
Now, the strict convexity of $f(\xi)$ for $|\xi| \ge 1$ gives that
$$f(D\overline{u}) > f(Dw) + \langle f_\xi(Dw), D \overline{u}-Dw \rangle$$
and
$$f(Du) > f(Dw) + \langle f_\xi(Dw), D u-Dw \rangle.$$
By adding up the previous two inequalities, we have
\begin{equation}\label{eq2}
    \int_{B_R \cap \Sigma} f(Dw)\,dx < \dfrac{1}{2} \int_{B_R \cap \Sigma} f(D \overline{u})\,dx + \dfrac{1}{2} \int_{B_R \cap \Sigma} f(D u)\,dx.
\end{equation}
Adding \eqref{eq1} and \eqref{eq2}, we get a contradiction with the minimality of $\overline{u}$ and $u$. Therefore, the set $\Sigma$ has zero measure, which implies that
$$\Vert D u \Vert_{L^\infty(B_\rho)} \le 2 + \Vert D \overline{u} \Vert_{L^\infty(B_\rho)}$$
and so, by \eqref{stima infty!!!}, we get
\begin{equation}
       \Vert D {u} \Vert_{L^\infty(B_{\rho})}
\le \dfrac{\widetilde C}{(R-\rho)^\sigma}\left(
\int_{B_{R}} \left[
|Du|^p+\Vert D \psi \Vert_{L^\infty(B_R)}^p+1 \right] \, dx
\right)^{\frac{1}{p}} . \notag
    \end{equation}    
    This completes the proof.\nc
\end{proof}

\section*{Acknowledgements}
\noindent The authors are members of the Gruppo Nazionale per l’Analisi Matematica,
la Probabilità e le loro Applicazioni (GNAMPA) of the Istituto Nazionale di Alta Matematica (INdAM). R. Giova and A.G. Grimaldi have been partially supported through the INdAM - GNAMPA 2026 Project ``Esistenza e regolarità per soluzioni di equazioni ellittiche e paraboliche anisotrope'' (CUP: E53C25002010001). 
A. Torricelli was supported by the Italian Ministry of University and Research (MUR) through the FIS 2 project \textit{SingMeas:"Singular Structures in the Geometry of Measures: decompositions, rigidity, and rectifiability"}, project code FIS-2023-02725 (CUP: E53C25001800001).
\section{References}
\printbibliography[heading=none]
\end{document}